\documentclass{amsart}

\usepackage[square, numbers, comma, sort&compress]{natbib}

\usepackage{textcomp}
\usepackage{charter}
\usepackage[]{bera}

\usepackage{multirow}
\usepackage[square, numbers, comma, sort&compress]{natbib}

\newcommand{\lvt}{\left|\kern-1.35pt\left|\kern-1.3pt\left|}
\newcommand{\rvt}{\right|\kern-1.3pt\right|\kern-1.35pt\right|}

\usepackage[foot]{amsaddr}
\usepackage[english]{babel}
\usepackage{hyperref}
\hypersetup{colorlinks=true,allcolors=blue}

\def\blue#1{\textcolor{blue}{#1}}

\usepackage[usenames,dvipsnames,svgnames,table,x11names]{xcolor}
\usepackage{pgfplots}
\usepackage{tikz}
\usepackage{tikz-3dplot}
\usetikzlibrary{calc,shadows,shapes.callouts,shapes.geometric,shapes.misc,positioning,patterns,decorations.pathmorphing,decorations.markings,decorations.fractals,decorations.pathreplacing,shadings,fadings}

\usepackage{longtable}
\usepackage{enumerate}
\allowdisplaybreaks

\usepackage{fancybox}
\usepackage[utf8]{inputenc}

\usepackage{rotating,multirow,pdflscape}
\usepackage{amssymb,latexsym,amsmath,amsthm}
\usepackage{mathrsfs}
\usepackage{mathtools,arydshln,mathdots}
\usepackage{bigints}
\usepackage{comment}

\makeatletter
\renewcommand*\env@matrix[1][*\c@MaxMatrixCols c]{%
 \hskip -\arraycolsep
 \let\@ifnextchar\new@ifnextchar
 \array{#1}}
\makeatother

\mathtoolsset{centercolon}
\usepackage[table]{xcolor}
\usepackage[toc,page]{appendix}

\usepackage{tocvsec2}

\usepackage{Baskervaldx}
\usepackage{newtxmath }

\newtheorem{coro}{Corollary}

\newtheorem{teo}{Theorem}
\newtheorem{pro}{Proposition}

\newtheorem{rem}{Remark}

\newcommand{\R}{\mathbb{R}}

\def\rmd{\mathrm{d}}

\newcommand{\deriv}[3][]{\frac{\rmd^{#1}{#2}}{{\rmd{#3}}^{#1}}}
\def\beq{\begin{equation}}
\def\eeq{\end{equation}}

\def\PII{\hbox{\rm P$_{\rm II}$}}

\def\PIV{\hbox{\rm P$_{\rm IV}$}}

\makeatletter
\def\@settitle{\begin{center}
 \baselineskip14\p@\relax
 \bfseries
 \uppercasenonmath\@title
 \@title
 \ifx\@subtitle\@empty\else
 \\[1ex]\uppercasenonmath\@subtitle
 \footnotesize\mdseries\@subtitle
 \fi
 \end{center}
}
\def\subtitle#1{\gdef\@subtitle{#1}}
\def\@subtitle{}
\makeatother

\title{On the asymptotic expansion of the recurrence coefficients for generalized Freud weights}



\author[Peter A. Clarkson]{Peter A. Clarkson\(^1\)}
\address{\(^1\)
School of Engineering, Mathematics and Physics, University of Kent, 
London and South East University Group, Canterbury, CT2 7NF, UK}
\email{p.a.clarkson@kent.ac.uk}

\author[Assil Fradi]{Assil Fradi\(^2\)}
\address{\(^2\)
Mathematical physics special functions and applications laboratory, Department of Mathematics, University of Sousse, Tunisia}
\email{assilfradi@ua.pt}

\author[Kerstin Jordaan]{Kerstin Jordaan\(^{3,4}\)}
\address{\(^3\)
College of Economic and Management Sciences, University of South Africa, Pretoria, 0003, South Africa}\address{\(^4\)
DSTI-NRF Centre of Excellence in Mathematical and Statistical Sciences (CoE-MaSS), South Africa}
\email{jordakh@unisa.ac.za}

\begin{document}

\begin{abstract}
Consider the generalized Freud weight
\begin{align*}
w(x;t,\lambda)=|x|^{2\lambda+1}\exp(-x^4+tx^2).
\end{align*}
For the recurrence coefficients $\beta_n(t;\lambda)$ of the associated monic orthogonal polynomials, we derive the asymptotic expansion as $n\to\infty$ through order
$n^{-5/2}$ and show that its coefficients have period two. The derived expansion differs from that in Theorem 4.1 of Clarkson and Jordaan [\textit{J.\ Approx.\ Theory}, \textbf{225} (2018) 148--175] from the coefficient $b_2$ onwards, that is, in the term of order $n^{-1/2}$. We prove that it holds to every order and that no expansion with parity-independent coefficients solves the string equation unless $\lambda=-\tfrac12$, and give
a recursion for all its coefficients. The same error appears in a recent preprint by Long, Tang and Min [arXiv:2608.08455v1].  As a corollary of the corrected expansion, Theorem 2.1a of Damelin [\textit{Math.\ Comp.}, \textbf{73} (2004) 191--209] is extended, for this weight, from $t\le0$
to all real $t$. 
\end{abstract}

\maketitle

\section{Introduction}\label{sec:1}
The generalized Freud weight is
\begin{align}\label{eq:weight}
  w(x;t,\lambda)=|x|^{2\lambda+1}\exp\bigl(-x^4+tx^2\bigr),
  \qquad x\in\R,\quad \lambda>-1,\quad t\in\R .
\end{align}
It is even, so the monic orthogonal polynomials $S_n(x;t)$ satisfy a three-term
recurrence relation with vanishing diagonal,
\begin{align}\label{eq:ttrr}
  x\,S_n(x;t)=S_{n+1}(x;t)+\beta_n(t;\lambda)\,S_{n-1}(x;t),
\end{align}
and the coefficients $\beta_n>0$ satisfy the string equation, a form of the
discrete Painlev\'{e} I equation,
\begin{align}\label{eq:string}
  \beta_n\bigl(\beta_{n-1}+\beta_n+\beta_{n+1}-\tfrac12 t\bigr)
  =\tfrac14\bigl[\,n+(2\lambda+1)\Delta_n\,\bigr],
  \qquad
  \Delta_n=\tfrac12\bigl[1-(-1)^n\bigr],
\end{align}
with $\beta_0=0$; see \cite{CJK2016,CJ2018,Magnus1995,VanAssche2018}.

Equations of this kind have a long history.  For the weight $\exp(-x^4)$ the
relation 
\begin{align*}
4\beta_n(\beta_{n-1}+\beta_n+\beta_{n+1})=n,
\end{align*}
goes back to Shohat \cite{Shohat1939}, {developing ideas due to Laguerre \cite{Laguerre1885} dating from 1885}.  Freud \cite{Freud1976} worked with the version that
contains the parity term, for the weights $|x|^\rho\exp(-x^4)$, and Nevai
\cite{Nevai1983} proved that, for $\exp(-x^4)$, the recurrence has exactly
one positive solution with $\beta_0=0$, {though it was not recognised at the time as a discrete Painlev\'{e} equation}.  For $\exp(-x^4+tx^2)$, Bonan and
Nevai \cite{BonanNevai1984} 
proved the analogous uniqueness result. 
{The equation was then rediscovered in the 1980s {and early 1990s} in models of gauge ﬁeld theory by Bessis, Itzykson and Zuber \cite{BIZ1980} and in quantum gravity by Br\'{e}zin and Kazakov \cite{BrezinK1990}, who showed that its continuum limit is the first Painlev\'{e} equation
\begin{align} 
\deriv[2]{w}{z}=6w^2+z,\label{eq:p1}
\end{align}
see also \cite{FIK1991}.}
Magnus \cite{Magnus1995} related the recurrence coefficients to solutions of the
fourth Painlev\'{e} equation
\begin{align}
\deriv[2]{w}{z}= \frac{1}{2w}\left(\deriv{w}{z}\right)^{\!2}+\tfrac32 w^3+4zw^2+2(z^2-\alpha)w +\frac{\beta}{w}, \label{eq:piv}
\end{align}
with $\alpha$ and $\beta$ constants.
For the weight
\eqref{eq:weight} itself,  Clarkson, Jordaan and Kelil \cite{CJK2016}
expressed $\beta_n$ in terms of Wronskians of parabolic cylinder functions,
which arise in the special function solutions of \eqref{eq:piv}, see \cite{Okamoto1986}.
Then Clarkson and Jordaan \cite{CJ2018}  studied the polynomials $S_n$ in
detail: the asymptotic behaviour of $\beta_n$ as $t\to\pm\infty$ and as
$n\to\infty$, the existence and uniqueness of positive solutions of
\eqref{eq:string}, and the zeros of $S_n$.  We refer to the monograph of Van
Assche \cite{VanAssche2018} for the general background. Throughout we write
\begin{align*}
  \mu:=2\lambda+1 .
\end{align*}
The value $\lambda=-\tfrac12$, that is $\mu=0$, gives back the classical
Freud weight $\exp(-x^4+tx^2)$, and $\mu$ is the coefficient of the only
term in \eqref{eq:string} that depends on the parity of $n$.

The leading behaviour is
\begin{align}\label{eq:leading}
  \lim_{n\to\infty}\frac{\beta_n(t;\lambda)}{\sqrt{n}}=\frac{\sqrt3}{6},
  \qquad t\in\R,\ \lambda>-1 .
\end{align}
For $t=0$ this is the quartic case of Freud's conjecture for the weights
$|x|^\rho\exp(-|x|^m)$, proved by Freud \cite{Freud1976}.  Magnus proved the
conjecture for every even $m$ \cite{Magnus1985,Magnus1986}, and Lubinsky,
Mhaskar and Saff \cite{LMS1988} proved it for more general exponential weights.
For $t\neq0$, \eqref{eq:leading} is stated in \cite[Corollary 4.2]{CJ2018}; it also
follows directly from Freud's argument, which we recall.  Since all
$\beta_k>0$, \eqref{eq:string} gives
\begin{align*}
\beta_n\bigl(\beta_n-\tfrac12t\bigr)<\tfrac14(n+\mu\Delta_n),
\end{align*}
so
$x_n:=\beta_n/\sqrt{n}$ is bounded, and \eqref{eq:string} divided by $n$ becomes
\begin{align*}
x_n(x_{n-1}+x_n+x_{n+1})=\tfrac14+o(1).
\end{align*}
Let $\ell=\liminf x_n$ and
$L=\limsup x_n$.  Then $\ell>0$, since otherwise the left-hand would tend
to $0$ along a subsequence.  Letting $n\to\infty$ along subsequences on which
$x_n\to L$ and $x_n\to\ell$ gives 
\begin{align*}
L(L+2\ell)\le\tfrac14\le\ell(\ell+2L).
\end{align*}
Hence $L\le\ell$, so $x_n$ converges, and its limit $x$ satisfies
$3x^2=\tfrac14$. 

For $t=0$, Lew and Quarles \cite{LewQuarles1983} obtained higher-order expansions for the weights $|x|^\rho \exp(-x^4)$, $\rho>-1$, while Nevai \cite{Nevai1983} treated the classical case $\rho=0$.
M\'at\'e, Nevai and
Zaslavsky \cite{MNZ1985} obtained asymptotic expansions for the weights
$\exp(-|x|^m)$ with $m$ even.  Bauldry, M\'at\'e and Nevai \cite{BMN1988}
proved, in a general setting, that a convergent solution of a system of
smooth recurrence equations has an asymptotic expansion, provided a
non-unimodularity condition holds, and applied this to $\exp\{-Q(x)\}$ with
$Q(x)$ an even polynomial.  Jha, M\'at\'e and Nevai \cite{JMN1990} considered
equations that depend on the residue class of $n$ modulo $r$, which leads to
$r$ separate expansions, one for each class; a dependence of this kind, with
$r=2$, is precisely what the parity term in \eqref{eq:string} produces.
Clarke and Shizgal \cite{ClarkeShizgal1993} gave the expansion for $t\in\R$
and $\lambda=-\tfrac12$, in connection with bimodal weights.

The Riemann--Hilbert method gives far more precise information.  For
$\exp\{-Q(x)\}$ with $Q(x)$ an even polynomial, Deift, Kriecherbauer, McLaughlin,
Venakides and Zhou \cite{DKMVZ1999} obtained strong asymptotics of the
orthogonal polynomials, together with the asymptotic behaviour of the
recurrence coefficients; this covers \eqref{eq:weight} for
$\lambda=-\tfrac12$.  Global asymptotics for $|x|^{2\alpha}\exp\{-Q(x)\}$, with
$Q(x)$ an even polynomial, were obtained by Wong and Zhang \cite{WongZhang2010}.
Vanlessen \cite{Vanlessen2007} treated the Laguerre-type weights
$u^\alpha\exp\{-Q(u)\}$ on $[0,\infty)$, with $Q(u)$ a polynomial with positive
leading coefficient, and observed that his results apply to symmetric
weights $|x|^\gamma\exp\{-Q(x^2)\}$.  With $u=x^2$ and $Q(u)=u^2-tu$, this
covers \eqref{eq:weight} for every $t\in\R$ and $\lambda>-1$: the even and
the odd polynomials correspond to $\alpha=\lambda$ and $\alpha=\lambda+1$,
and the recurrence coefficients of these two Laguerre-type weights are
$\beta_{2n}+\beta_{2n+1}$, $\beta_{2n-1}\beta_{2n}$ and
$\beta_{2n+1}+\beta_{2n+2}$, $\beta_{2n}\beta_{2n+1}$.  Theorem 2.1 of
\cite{Vanlessen2007} gives the first two terms of these coefficients
explicitly and states that the remainders have asymptotic expansions in
powers of $n^{-1/2}$.

An explicit expansion for general $\lambda$ and $t$ was done in \cite[Theorem 4.1]{CJ2018}. As
$n\to\infty$,
\begin{align}\label{eq:published}
  \beta_n(t;\lambda)=\frac{\sqrt{3}\,n^{1/2}}{6}
  \Bigl\{1+b_1n^{-1/2}+b_2n^{-1}+b_3n^{-3/2}+b_4n^{-2}
        +\mathcal{O}(n^{-5/2})\Bigr\}
\end{align}
with
\begin{align}\label{eq:published-b}
  b_1=\frac{\sqrt3\,t}{6},\qquad
  b_2=\frac{t^2+12\mu\Delta_n}{24},\qquad
  b_3=0,\qquad
  b_4=-\,\frac{t^4+24\mu\Delta_nt^2+48\bigl(3\mu^2\Delta_n^2-1\bigr)}{1152}.
\end{align}
In particular \eqref{eq:published-b} asserts that $\beta_{2n}$ is independent
of $\lambda$ to all computed orders. 
In fact \eqref{eq:published-b} is correct only for $\lambda=-\tfrac12$.
Correcting it is the first step of this note, but not the last.  Once the
right coefficients are known, one can show that the expansion is a true
asymptotic expansion, valid to any order, and that all its coefficients come
out of one recursion, in which even and odd $n$ are handled together.  A
consequence is that the ratio asymptotics of \cite[Theorem~2\blue{.1a}]{Damelin2004} hold for every real $t$.  We begin with the following corrected form of \cite[Theorem~4.1]{CJ2018}.

\begin{teo}\label{thm:main}
As $n\to\infty$,
\begin{align}\label{eq:corrected}
  \beta_n(t;\lambda)=\frac{\sqrt{3}\,n^{1/2}}{6}
  \left\{1+\sum_{k=1}^{4}b_k\,n^{-k/2}+\mathcal{O}\bigl(n^{-5/2}\bigr)\right\},
\end{align}
where, with $\mu=2\lambda+1$ and $\Delta_n=\tfrac12[1-(-1)^n]$,
\begin{subequations}\label{eq:corrected-b}\begin{align}
  b_1&=\frac{\sqrt3\,t}{6},
  &b_2&=\frac{t^2+12\mu(3\Delta_n-1)}{24},\\[4pt]
  b_3&=\frac{\sqrt3\,\mu t\,(2\Delta_n-1)}{4},
  &b_4&=-\frac{t^4-24\mu(21\Delta_n-11)t^2-144\mu^2(2-3\Delta_n)-48}{1152}.
\end{align}\end{subequations}
\end{teo}

Written out in the two parities, \eqref{eq:corrected-b} gives
\begin{subequations}\begin{align}
  \beta_{2n}&=\frac{\sqrt6\,n^{1/2}}{6}
  \Biggl\{1+\frac{\sqrt6\,t}{12\,n^{1/2}}+\frac{t^2-12\mu}{48\,n}
        -\frac{\sqrt6\,t\mu}{16\,n^{3/2}} 
        -\frac{t^4+264\mu t^2-288\mu^2-48}{4608\,n^{2}}
        +\mathcal{O}\bigl(n^{-5/2}\bigr)\Biggr\},
  \label{eq:even}\\[8pt]
  \beta_{2n+1}&=\frac{\sqrt3\,(2n+1)^{1/2}}{6}
  \Biggl\{1+\frac{\sqrt3\,t}{6\,(2n+1)^{1/2}}+\frac{t^2+24\mu}{24\,(2n+1)}
        +\frac{\sqrt3\,t\mu}{4\,(2n+1)^{3/2}} \label{eq:odd}\\&\hspace{5.2cm}
        -\frac{t^4-240\mu t^2+144\mu^2-48}{1152\,(2n+1)^{2}}
        +\mathcal{O}\bigl(n^{-5/2}\bigr)\Biggr\}.\notag
\end{align}\end{subequations}

Two features distinguish \eqref{eq:corrected-b} from \eqref{eq:published-b}.

\begin{enumerate}
\item The coefficient $\beta_{2n}$ is not independent of $\lambda$.  The forcing term
  $\mu\Delta_n$ in \eqref{eq:string} alternates between $0$ and $\mu$, and an alternating forcing together with the particular coupling in the string equation
  cannot leave one subsequence untouched.  This is the structural signature of
  the discrepancy, and Proposition \ref{prop:impossible} below makes it
  precise.
\item The coefficient $b_3$ does not vanish. It equals
  $\pm\sqrt3\,\mu t/4$, is purely oscillating, and is zero precisely when
  $t=0$ or $\lambda=-\tfrac12$.  The two cases are not equivalent.  For $t=0$
  and $\mu\neq0$ only this term disappears: the values of $b_2$ in
  \eqref{eq:published-b} and \eqref{eq:corrected-b} still differ by
  $\mu(2\Delta_n-1)/2=\pm\mu/2$.  For $\lambda=-\tfrac12$, that is $\mu=0$,
  the coefficients $b_1,\dots,b_4$ of the two expansions coincide for every
  $t\in\R$.  

The expansions of \cite{Nevai1983}, for $t=0$, and of
\cite{ClarkeShizgal1993}, for $t\in\R$, belong to this second case. For $t=0$ and arbitrary $\lambda>-1$, the parity-dependent expansion was obtained by Lew and Quarles \cite{LewQuarles1983}. For general fixed $t$, the expansions also follow from Vanlessen \cite[Theorem 2.1]{Vanlessen2007} after the transformation $u=x^2$; see
Remark~\ref{rem:literature}.

\end{enumerate}
 
The layout  of the paper is as follows.  In
Section~\ref{sec:derivation} we derive the coefficients $b_1,\dots,b_4$
and prove Theorem~\ref{thm:main}, the existence of the expansion being a
consequence of \cite[Theorem~1.1]{BMN1988}.  The
same derivation gives a recursion for all the coefficients
(Theorem~\ref{thm:general}), from which we compute $b_5$ and $b_6$ (Corollary~\ref{coro}). These results are presented in Section~\ref{sec:recursion}.  We then compare our results with the expansion of
Lew and Quarles \cite{LewQuarles1983} for $t=0$, with the theorem of
Vanlessen \cite{Vanlessen2007}, and with the preprint \cite{LTM2026}, where the
same error occurs.  In Section~\ref{sec:ratio} we show, as a corollary of
Theorem~\ref{thm:main}, that Theorem~4.4 of \cite{CJ2018}, with the correct
normalization, holds for every real $t$; this extends for this weight a
result of Damelin \cite{Damelin2004}.  Section~\ref{sec:conclusion}
contains some concluding remarks.

\section{Derivation}\label{sec:derivation}

Because the right-hand of \eqref{eq:string} contains a period two term in $n$, we look for a solution of the following form, which involves two independent sets of coefficients, one for even and one for odd indices:
\begin{align}\label{eq:ansatz}
  \beta_N=\frac{\sqrt3\,N^{1/2}}{6}
  \Bigl\{1+\sum_{k\ge1}b_k(\Delta_N)\,N^{-k/2}\Bigr\},
  \qquad \Delta_N=\tfrac12\bigl[1-(-1)^N\bigr].
\end{align}
The essential point is that the parity indicator flips under a unit shift,
\begin{align}\label{eq:flip}
  \Delta_{n\pm1}=1-\Delta_n,
\end{align}
so that $\beta_{n\pm1}$ is governed by the other family.  Fix the parity
of $n$ and denote
\begin{align*}
  B_k:=b_k(\Delta_n),\qquad C_k:=b_k(1-\Delta_n).
\end{align*}
Substituting \eqref{eq:ansatz} into \eqref{eq:string}, expanding in powers of
$n^{1/2}$ and equating coefficients gives, at the first few
orders (we use $B_0=C_0=1$),
\begin{align}
  n^{1/2}:&\quad 4B_1+2C_1=\sqrt3\,t, \label{eq:o1}\\
  n^{0}:&\quad
     4B_2+2C_2=3\mu\Delta_n-B_1^2-2B_1C_1+\sqrt3\,tB_1,
     \label{eq:o2}\\
  n^{-1/2}:&\quad
     4B_3+2C_3=\sqrt3\,tB_2-2B_1B_2-2B_1C_2-2B_2C_1, \label{eq:o3}\\
  n^{-1}:&\quad
     4B_4+2C_4=\tfrac14+\sqrt3\,tB_3-2B_1B_3-2B_1C_3-B_2^2-2B_2C_2-2B_3C_1.
     \label{eq:o4}
\end{align}
Each of \eqref{eq:o1}--\eqref{eq:o4} comes with its companion, obtained by
interchanging $B_k\leftrightarrow C_k$ and replacing $\Delta_n$ by $1-\Delta_n$;
the two must be solved together, and it is where the coefficients acquire their parity dependence.

From \eqref{eq:o1} and its companion, $4B_1+2C_1=4C_1+2B_1=\sqrt3\,t$, hence
\begin{align}\label{eq:b1}
  B_1=C_1=\tfrac16{\sqrt3\,t}.
\end{align}
Substituting \eqref{eq:b1} into \eqref{eq:o2} and simplifying,
\begin{align}\label{eq:o2s}
  4B_2+2C_2=3\mu\Delta_n+\tfrac14t^2,
  \qquad
  4C_2+2B_2=3\mu(1-\Delta_n)+\tfrac14t^2 .
\end{align}
Subtracting and adding,
\begin{align}\label{eq:b2split}
  B_2-C_2=\frac{3\mu(2\Delta_n-1)}{2},
  \qquad
  B_2+C_2=\frac{\mu}{2}+\frac{t^2}{12},
\end{align}
so that
\begin{align}\label{eq:b2}
  B_2=\frac{t^2}{24}+\frac{\mu(3\Delta_n-1)}{2}
     =\frac{t^2+12\mu(3\Delta_n-1)}{24},
\end{align}
which is the coefficient $b_2$ of Theorem \ref{thm:main}. Continuing, \eqref{eq:o3} with \eqref{eq:b1} collapses to
\begin{align}\label{eq:o3s}
  4B_3+2C_3=2B_1(B_2-C_2),\qquad
  4C_3+2B_3=2B_1(C_2-B_2).
\end{align}
Adding gives $B_3+C_3=0$; substituting $C_3=-B_3$ into the first then gives
\begin{align}\label{eq:b3}
  B_3=B_1\bigl(B_2-C_2\bigr)
     =\frac{\sqrt3\,t}{6}\times\frac{3\mu(2\Delta_n-1)}{2}
     =\frac{\sqrt3\,\mu t\,(2\Delta_n-1)}{4}.
\end{align}
Hence $b_3$ is driven entirely by the difference $B_2-C_2$.  If the two parities are identified, the right-hand of \eqref{eq:o3s} vanishes and we obtain $b_3=0$.

It remains to solve \eqref{eq:o4}. As before, subtracting and then adding the
companion equation determines the two unknowns.

Substituting $B_1=C_1=\sqrt3\,t/6$ into \eqref{eq:o4} and using $C_3=-B_3$, the
terms involving $B_3$ and $C_3$ reduce to
\begin{align}
  \sqrt3\,tB_3-2B_1B_3-2B_1C_3-2B_3C_1
  &=\tfrac{2}{3}\sqrt3\,t\,B_3
   =\tfrac{1}{2}\mu t^2(2\Delta_n-1),
  \label{eq:b3collapse}
\end{align}
by \eqref{eq:b3}. Thus \eqref{eq:o4} becomes
\begin{align}\label{eq:o4s}
  4B_4+2C_4=\tfrac14+\tfrac12{\mu t^2(2\Delta_n-1)}-B_2^2-2B_2C_2.
\end{align}
Its companion is obtained by exchanging $B\leftrightarrow C$ and replacing
$\Delta_n$ by $1-\Delta_n$.

Subtracting the companion equation from \eqref{eq:o4s} and using
\eqref{eq:b2split} gives
\begin{align}\label{eq:b4diff}
  B_4-C_4=\frac{\mu t^2(2\Delta_n-1)-(B_2-C_2)(B_2+C_2)}{2}
  =\frac{\mu(2\Delta_n-1)\bigl(7t^2-6\mu\bigr)}{16}.
\end{align}

Adding the companion equation instead yields
\begin{align}\label{eq:b4sum}
  6(B_4+C_4)=\frac12-\frac{(6\mu+t^2)^2}{96}+\frac{9\mu^2}{8},
  \qquad\text{hence}\qquad
  B_4+C_4=\frac{-t^4-12\mu t^2+72\mu^2+48}{576}.
\end{align}
Here we used $B_2^2+C_2^2+4B_2C_2=\tfrac32(B_2+C_2)^2-\tfrac12(B_2-C_2)^2$,
together with $(2\Delta_n-1)^2=1$ for $\Delta_n\in\{0,1\}$. In particular,
$B_4+C_4$ is independent of $\Delta_n$.

Finally, combining \eqref{eq:b4diff} and \eqref{eq:b4sum} in
$B_4=\tfrac12(B_4+C_4)+\tfrac12(B_4-C_4)$ gives
\begin{align}\label{eq:b4}
  B_4=\frac{-t^4+24\mu(21\Delta_n-11)t^2+144\mu^2(2-3\Delta_n)+48}{1152},
\end{align}
which is the coefficient $b_4$ in Theorem \ref{thm:main}.

It remains to show that the expansion is asymptotic, that is, that
\eqref{eq:corrected} holds with the stated remainder. Put $\xi=\sqrt3/6$ and
\begin{align*}
  y_{1,p}=\frac{\beta_{2p}}{\sqrt{2p}}-\xi,\qquad
  y_{2,p}=\frac{\beta_{2p+1}}{\sqrt{2p+1}}-\xi,\qquad p\ge1 .
\end{align*}
Then
\begin{align*}
  \beta_{2p}&=\sqrt{2p}\,(\xi+y_{1,p}),&&
  \beta_{2p+1}=\sqrt{2p+1}\,(\xi+y_{2,p}),
\\
  \beta_{2p+2}&=\sqrt{2p+2}\,(\xi+y_{1,p+1}),&&
  \beta_{2p+3}=\sqrt{2p+3}\,(\xi+y_{2,p+1}).
\end{align*}
For $n=2p+1$, we have $\Delta_n=1$, and dividing \eqref{eq:string} by
$2p+1$ yields $F_1=0$, where
\begin{multline*}
  F_1:=(\xi+y_{2,p})\left[\sqrt{\frac{2p}{2p+1}}\,(\xi+y_{1,p})
   +(\xi+y_{2,p}) 
  +\sqrt{\frac{2p+2}{2p+1}}\,(\xi+y_{1,p+1})
   -\frac{t}{2\sqrt{2p+1}}\right]
   -\frac14\Bigl(1+\frac{\mu}{2p+1}\Bigr).
\end{multline*}
For $n=2p+2$, we have $\Delta_n=0$, and dividing \eqref{eq:string} by
$2p+2$ yields $F_2=0$, where
\begin{align*}
  F_2:=(\xi+y_{1,p+1})\left[\sqrt{\frac{2p+1}{2p+2}}\,(\xi+y_{2,p})
   +(\xi+y_{1,p+1})
   +\sqrt{\frac{2p+3}{2p+2}}\,(\xi+y_{2,p+1})
   -\frac{t}{2\sqrt{2p+2}}\right]-\frac14 .
\end{align*}
Setting $s=p^{-1/2}$, we have $2p=2/s^2$, $2p+1=(2+s^2)/s^2$,
$2p+2=(2+2s^2)/s^2$, and $2p+3=(2+3s^2)/s^2$. Hence, for instance,
\begin{align*}
  \frac{2p}{2p+1}=\frac{2}{2+s^2},\qquad
  \frac{1}{\sqrt{2p+1}}=\frac{s}{\sqrt{2+s^2}},\qquad
  \frac{\mu}{2p+1}=\frac{\mu s^2}{2+s^2},
\end{align*}
and similarly for the other coefficients. Therefore, $F_1$ and $F_2$ are
polynomials in $y_{1,p},y_{2,p},y_{1,p+1},y_{2,p+1}$ whose coefficients are
analytic functions of $s=p^{-1/2}$ near $s=0$. The two equations thus form
the system
\begin{align*}
  F_\nu\bigl(p^{-1/2};\,y_{1,p},\,y_{2,p},\,y_{1,p+1},\,y_{2,p+1}\bigr)=0,
  \qquad \nu=1,2 .
\end{align*}

By
\eqref{eq:leading}, we have $y_{1,p}\to0$ and $y_{2,p}\to0$.

At the origin,
\begin{align*}
  \Bigl[\,\sum_{j=0}^{1}z^j\,
  \frac{\partial F_\nu}{\partial y_{\kappa,p+j}}\Bigr]_{\nu,\kappa=1,2}
  =\xi\begin{pmatrix}1+z&4\\ 4z&1+z\end{pmatrix},
  \qquad
  \det=\xi^2\bigl(z^2-14z+1\bigr),
\end{align*}
and the zeros $z=7\pm4\sqrt3$ of this determinant do not lie on the unit
circle. These are precisely the hypotheses of \cite[Theorem 1.1]{BMN1988},
where the equations may depend on the index through a negative power of it,
here $p^{-1/2}$. Consequently, $y_{1,p}$ and $y_{2,p}$ admit asymptotic
expansions in powers of $p^{-1/2}$ to every order.

Since $n=2p$ or $n=2p+1$, it follows that, for each parity, the normalized sequence $6\beta_n/\sqrt{3n}$ admits an asymptotic expansion in powers of $n^{-1/2}$ to arbitrary finite order.
Its coefficients satisfy \eqref{eq:o1}--\eqref{eq:o4} and their
companions. At each order, these relations determine $(B_k,C_k)$ uniquely
through a linear system with matrix
$\bigl(\begin{smallmatrix}4&2\\2&4\end{smallmatrix}\bigr)$; hence they are
precisely the coefficients obtained above.

This proves \eqref{eq:corrected} with remainder $\mathcal{O}(n^{-5/2})$ and
completes the proof of Theorem \ref{thm:main}.

\begin{pro}\label{prop:impossible}
If $\mu\neq0$ there is no expansion of the form \eqref{eq:ansatz} with
parity-independent coefficients that satisfies \eqref{eq:string}.  Indeed any
solution must have
\begin{align*}
  b_2(1)-b_2(0)=\tfrac32\mu\neq0 .
\end{align*}
\end{pro}

\begin{proof}
Take $n$ odd, so that $\Delta_n=1$, $B_2=b_2(1)$ and $C_2=b_2(0)$.  The first
relation in \eqref{eq:b2split} then reads $b_2(1)-b_2(0)=\tfrac32\mu$.
Parity-independent coefficients would require $b_2(1)=b_2(0)$, which is
impossible when $\mu\neq0$.
\end{proof}

We stress that Proposition \ref{prop:impossible} is not the error made in
\cite{CJ2018}.  The coefficients \eqref{eq:published-b} do depend on
$\Delta_n$, just as those in \eqref{eq:corrected-b} do.  What goes wrong in
\cite{CJ2018} is that the same values $b_k(\Delta_n)$ are kept in the
expansions of $\beta_{n\pm1}$, whereas $n\pm1$ has the opposite parity and one
should use $b_k(1-\Delta_n)$; in our notation, $C_k$ is replaced by $B_k$.
Proposition \ref{prop:impossible} shows why this cannot be right: the two
values of $b_2$ differ by $\tfrac32\mu$, so they may be interchanged only if
$\mu=0$.

\section{A recursion for all coefficients and explicit Expansion up to Order Six}\label{sec:recursion}

\begin{teo}\label{thm:general}
Let $t\in\R$, $\lambda>-1$ and $\mu=2\lambda+1$.  For every $K\ge1$,
\begin{align}\label{eq:allorders}
  \beta_n(t;\lambda)=\frac{\sqrt3}{6}\,n^{1/2}
  \Bigl\{1+\sum_{k=1}^{K}\frac{b_k(\Delta_n)}{n^{k/2}}
  +\mathcal{O}\bigl(n^{-(K+1)/2}\bigr)\Bigr\},
  \qquad n\to\infty,
\end{align}
where the coefficients are determined recursively as follows.  Put
$b_0(\Delta_n)=b_0(1-\Delta_n)=1$,
\begin{align*}
  \gamma_{k,j}=2\binom{ \frac{1-k}{2}}{2j},
  \qquad
  E_k(1-\Delta_n)=\sum_{0\le j\le k/4}\gamma_{k-4j,\,j}\;b_{k-4j}(1-\Delta_n),
\end{align*}
and, for $m\ge1$,
\begin{align*}
  R_m(\Delta_n)={}&3\mu\Delta_n\,\delta_{m2}+\sqrt3\,t\,b_{m-1}(\Delta_n)
  -\sum_{i=1}^{m-1}b_i(\Delta_n)\bigl[b_{m-i}(\Delta_n)+E_{m-i}(1-\Delta_n)\bigr] -\sum_{j=1}^{\lfloor m/4 \rfloor}\gamma_{m-4j,\,j}\;b_{m-4j}(1-\Delta_n),
\end{align*}
where $\delta_{m2}$ equals $1$ if $m=2$ and $0$ otherwise.  Then
\begin{align}\label{eq:recursion}
  b_m(\Delta_n)=\frac{2R_m(\Delta_n)-R_m(1-\Delta_n)}{6},
  \qquad m\ge1,
\end{align}
where $R_m(1-\Delta_n)$ is obtained from $R_m(\Delta_n)$ by replacing
$\Delta_n$ with $1-\Delta_n$ throughout.
\end{teo}

\begin{proof}
We look for a solution of the string equation \eqref{eq:string} of the form
\begin{align}\label{rec:ansatz}
  \beta_N=\frac{\sqrt3}{6}\,N^{1/2}\sum_{k\ge0}\frac{b_k(\Delta_N)}{N^{k/2}},
  \qquad b_0=1,
\end{align}
where $\Delta_N=\tfrac12[1-(-1)^N]$ equals $0$ for even $N$ and $1$ for odd
$N$. We write
\begin{align*}
  B_k=b_k(\Delta_n),\qquad C_k=b_k(1-\Delta_n),\qquad B_0=C_0=1 .
\end{align*}
So the $B_k$ are the coefficients of $\beta_n$, while the $C_k$ are the
coefficients of both neighbours $\beta_{n-1}$ and $\beta_{n+1}$.
Expanding $\beta_{n}$ in powers of $n^{-1/2}$
\begin{align}\label{rec:bn}
  \frac{\beta_n}{\frac{1}{6}\sqrt{3n}}=\sum_{k\ge0}\frac{B_k}{n^{k/2}}
  =1+\frac{B_1}{n^{1/2}}+\frac{B_2}{n}+\frac{B_3}{n^{3/2}}+\cdots .
\end{align}
We now use
\begin{align*}
  (n\pm1)^{(1-k)/2}=n^{(1-k)/2}\Bigl(1\pm\frac1n\Bigr)^{(1-k)/2},
\end{align*}
which gives
\begin{align*}
  \frac{\beta_{n\pm1}}{\frac{1}{6}\sqrt{3n}}
  =\sum_{k\ge0}\frac{C_k}{n^{k/2}}\Bigl(1\pm\frac1n\Bigr)^{(1-k)/2}.
\end{align*}
By the binomial
series $(1\pm x)^a=\sum_{j\ge0}\binom{a}{j}(\pm x)^j$, we obtain
\begin{align*}
  \frac{\beta_{n-1}+\beta_{n+1}}{\frac{1}{6}\sqrt{3n}}
  =\sum_{k\ge0}\sum_{j\ge0}\gamma_{k,j}\,\frac{C_k}{n^{k/2+2j}}.
\end{align*}
We collect the terms with the same power of $n$.  The power $n^{-m/2}$ arises when $k+4j=m$, so
\begin{align}\label{rec:bn2}
  \frac{\beta_{n-1}+\beta_{n+1}}{\frac{1}{6}\sqrt{3n}}=\sum_{m\ge0}\frac{E_m}{n^{m/2}} .
\end{align}
We divide \eqref{eq:string} by $\left(\frac{1}{6}\sqrt{3n}\right)^2 $, then we use~\eqref{rec:bn} and~\eqref{rec:bn2} to obtain,
\begin{align}\label{rec:product}
  \Bigl(\sum_{j\ge0}\frac{B_j}{n^{j/2}}\Bigr)
  \Bigl(\sum_{l\ge0}\frac{B_l+E_l}{n^{l/2}}-\frac{\sqrt3\,t}{n^{1/2}}\Bigr)
  =3+\frac{3\mu\Delta_n}{n}.
\end{align}
Comparing the coefficients of $n^{-m/2}$ in ~\eqref{rec:product} gives
\begin{align}\label{rec:orderm}
  \sum_{j=0}^{m}B_i\,\bigl(B_{m-j}+E_{m-j}\bigr)-\sqrt3\,t\,B_{m-1}
  =\begin{cases}
     3, & m=0,\\
     3\mu\Delta_n, & m=2,\\
     0, & \text{otherwise},
   \end{cases}
\end{align}
with the convention $B_{-1}=0$.
 
Now take $m\ge1$. If all coefficients of order less than $m$
are known then the two new unknowns $B_m$ and $C_m$ show up in \eqref{rec:orderm} in only two places:
\begin{itemize}
\item in the term $j=0$, which equals $B_0(B_m+E_m)=B_m+2C_m+(E_m-2C_m)$; 
\item in the term $j=m$, which equals $B_m(B_0+E_0)=B_m(1+2)=3B_m$.
\end{itemize}
Finally, we move all of these known terms to the right, we are left with
\begin{align}\label{rec:linear}
  4B_m+2C_m=R_m(\Delta_n),
\end{align} 
 
Writing the string equation at $n+1$ instead of $n$ gives the equation 
\begin{align}\label{rec:companion}
4C_m+2B_m=R_m(1-\Delta_n).
\end{align}
Together, \eqref{rec:linear} and \eqref{rec:companion} form the linear
system
\begin{align*}
  \begin{pmatrix}4&2\\2&4\end{pmatrix}
  \begin{pmatrix}B_m\\ C_m\end{pmatrix}
  =\begin{pmatrix}R_m(\Delta_n)\\ R_m(1-\Delta_n)\end{pmatrix}.
\end{align*}
 Equivalently, we obtain
\begin{align*}
  \begin{pmatrix}B_m\\ C_m\end{pmatrix}
  =\frac1{6}\begin{pmatrix}2&-1\\-1&2\end{pmatrix}
   \begin{pmatrix}R_m(\Delta_n)\\ R_m(1-\Delta_n)\end{pmatrix},
\end{align*}
which completes the proof.
\end{proof}

\begin{rem}{\rm
Since $\Delta_n^2=\Delta_n$, we may write
$R_m(\Delta_n)=P_m+\Delta_n Q_m$, where $P_m$ and $Q_m$ do not depend on
$\Delta_n$.  Then
$R_m(1-\Delta_n)=P_m+Q_m-\Delta_nQ_m$, and \eqref{eq:recursion} becomes
\begin{equation}\label{simp}
  b_m(\Delta_n)=\frac{P_m+(3\Delta_n-1)\,Q_m}{6},
  \qquad m\ge1 .
\end{equation}
}\end{rem}

\begin{coro}\label{coro}
The coefficients $b_5$ and $b_6$ are given by:
\begin{align*}
  b_5&=\frac{\sqrt3\,t\bigl[\,1+9\mu(3\mu-t^2)-18\Delta_n\mu(2\mu-t^2)\,\bigr]}{144},
  \\
  b_6&=\frac{t^6-144t^2-36\mu\bigl(48\mu^2-192\mu t^2+41t^4+288\bigr)
       +36\Delta_n\mu\bigl(83t^4-252\mu t^2+528\bigr)}{27648}.
\end{align*}
\end{coro}

\begin{proof}
Using the coefficients obtained in Section~\ref{sec:derivation}, put $s=\sqrt3\,t/6$.
\begin{itemize}
    \item  The coefficient $b_5$: The definition of $R_5$ reduces to
\begin{align*}
  R_5=2s\,(B_4-C_4)+\frac{s}{4}-2B_3C_2 .
\end{align*}
Inserting the expressions above, we obtain $R_5(\Delta_n)=P_5+\Delta_nQ_5$
with
\begin{align*}
  P_5=\frac{\sqrt3\,t\,(1+15\mu^2-3\mu t^2)}{24},\qquad
  Q_5=\frac{\sqrt3\,\mu t\,(t^2-2\mu)}{4}.
\end{align*}
Using~\eqref{simp},
\begin{align*}
  b_5=\frac{P_5+(3\Delta_n-1)Q_5}{6}
  =\frac{\sqrt3\,t}{144}\Bigl[1+15\mu^2-3\mu t^2
   +6\mu(3\Delta_n-1)(t^2-2\mu)\Bigr].
\end{align*}
\item The coefficient $b_6$: In the same way, the definition of $R_6$ reduces to
\begin{align*}
  R_6=2s\,(B_5-C_5)-2\bigl(B_2B_4+B_2C_4+B_4C_2\bigr)
  +B_3^2+\frac{B_2}{4}-\frac{3C_2}{4},
\end{align*}
and inserting the values of $B_k$ and $C_k$, $k\le5$, we obtain
$R_6(\Delta_n)=P_6+\Delta_nQ_6$ with
\begin{align*}
  P_6=\frac{t^6-144t^2-480\mu t^4+3888\mu^2t^2-1728\mu^3-4032\mu}{4608},
  \qquad
  Q_6=\frac{\mu\,(83t^4-252\mu t^2+528)}{384}.
\end{align*}
By~\eqref{simp}, we obtain $b_6=\frac{P_6+(3\Delta_n-1)Q_6}{6}$, that is
  \begin{align*}
  b_6=\frac{t^6-144t^2-480\mu t^4+3888\mu^2t^2-1728\mu^3-4032\mu
   +12\mu(3\Delta_n-1)\bigl(83t^4-252\mu t^2+528\bigr)}{27648}.
\end{align*}
\end{itemize}
\end{proof}

\begin{rem}{\rm\label{rem:literature}
Lew and Quarles \cite[Section 8]{LewQuarles1983} obtained parity-dependent asymptotic expansions for the recurrence coefficients associated with the weights $|x|^\rho\exp(-x^4)$, for arbitrary $\rho>-1$. Their variable $\xi_n^*$ corresponds to $\beta_n(0;\lambda)$, with $\rho=2\lambda+1=\mu$. Under this identification, their formulas (8.5)–(8.6) agree with \eqref{eq:tzero}, and their coefficients of $n^{-3}$ in the normalized expansions also agree with the $t=0$ specialization of Corollary~\ref{coro}. Their Theorem 8.2 establishes the asymptotic validity of these expansions to all orders.
{The expansions of Nevai \cite{Nevai1983} for $t=0$ and of Clarke and Shizgal \cite{ClarkeShizgal1993} for $t\in\mathbb R$ concern $\lambda=-\tfrac12$, or $\mu=0$. In this special case, the coefficients in \eqref{eq:published-b} and \eqref{eq:corrected-b} coincide, and both expansions reduce to}
\begin{align}\label{eq:muzero}
  \beta_n\bigl(t;-\tfrac12\bigr)\sim\frac{\sqrt3\,n^{1/2}}{6}
  \Bigl\{1+\frac{\sqrt3\,t}{6\,n^{1/2}}+\frac{t^2}{24\,n}
  +\frac{48-t^4}{1152\,n^2}+\cdots\Bigr\},
\end{align}
which for $t=0$ is the classical expansion
$\sqrt{n/12}\,\{1+1/(24n^2)+\cdots\}$ for the weight $\exp(-x^4)$. These results are therefore compatible with both \eqref{eq:published} and \eqref{eq:corrected}.

{Vanlessen \cite[Theorem 2.1]{Vanlessen2007} provides asymptotic expansions for both the recurrence coefficients and the leading coefficients of orthonormal polynomials associated with Laguerre-type weights. Taking $Q(u)=u^2-tu$ and using $u=x^2$, the even and odd polynomials associated with \eqref{eq:weight} correspond to the parameters $\alpha=\lambda$ and $\alpha=\lambda+1$, respectively. Let $\gamma_p^{(\alpha)}$ denote the positive leading coefficient of the orthonormal polynomial for $u^\alpha \exp(-u^2+tu)$, and let $a_p^{(\alpha)}$ denote its diagonal recurrence coefficient. The exact identities
\begin{align*}
\beta_{2p+1}
=\left(\frac{\gamma_p^{(\lambda)}}{\gamma_p^{(\lambda+1)}}\right)^2,
\qquad
\beta_{2p}=a_p^{(\lambda)}-\beta_{2p+1}
\end{align*}
allow the individual even and odd subsequences to be recovered. Substituting Vanlessen’s formulas (2.6) and (2.7) into these identities and expressing the results in the original index $n$ recovers the coefficients $b_2$ and $b_3$ in \eqref{eq:corrected-b}. Thus his explicit formulas provide an independent check of the corrected parity dependence.}

{To exhibit the discrepancy explicitly at $t=0$ and $\mu\ne0$, note that $b_1=b_3=0$, so that \eqref{eq:corrected} becomes}
\begin{align}\label{eq:tzero}
  \beta_n(0;\lambda)\sim\frac{\sqrt3\,n^{1/2}}{6}\times
  \begin{cases}
   1-\dfrac{\mu}{2n}+\dfrac{6\mu^2+1}{24n^2}+\cdots, & n\ \text{even},\\[8pt]
   1+\dfrac{\mu}{n}+\dfrac{1-3\mu^2}{24n^2}+\cdots, & n\ \text{odd},
  \end{cases}
\end{align}
whereas \eqref{eq:published} gives
$1+\dfrac{1}{24n^2}$ for $n$ even and
$1+\dfrac{\mu}{2n}+\dfrac{1-3\mu^2}{24n^2}$ for $n$ odd.

Thus, the discrepancy in $b_2$ occurs for every value of $t$ as soon as
$\mu\neq0$, whereas the discrepancy in $b_3$ appears only when $t\neq0$ as
well.
}\end{rem}

\begin{rem}{\rm\label{rem:LTM}
The same difficulty occurs in the recent preprint~\cite{LTM2026}, 
 which considers the weights 
\begin{equation}\label{eq:LTM}
|x|^{2\lambda+1}\exp\left(-\sum_{k=1}^{m}t_kx^{2k}\right),\qquad x\in\mathbb{R},\quad\lambda >-1,\end{equation}
where $t_1,t_2,\ldots,t_m$ are constants, with $t_m>0$. For these weights $\beta_n$ satisfies the $m$-th member of a discrete Painlev\'e~I hierarchy, with the same parity term $\mu\Delta_n$ on the right-hand side as in \eqref{eq:string}.  Their general description of the expansions \cite[Theorem~8]{LTM2026} is not affected, but two of its applications are, as soon as $\lambda\neq-\tfrac12$.  Note that the quantity denoted $\Delta_n$ in \cite{LTM2026} is $\mu\Delta_n$ in our notation.

The first is \cite[Theorem~9]{LTM2026}, which concerns the case
$t_1=\dots=t_{m-1}=0$, $t_m>0$, and states that $\ln\beta_n$ has an
expansion in powers of $n^{-1}$ whose coefficients do not depend on $n$.
This cannot hold when $\mu\neq0$.  Applying \cite[Theorem~2.1 and Remark~2.3]{Vanlessen2007}  to $u^\alpha \exp(-t_m u^m)$, for $\alpha=\lambda$ and $\alpha=\lambda+1$, and using the identities in Remark \ref{rem:literature} gives
\begin{align*}
\beta_{2p}
=N_1(2p)^{1/m}\left\{1-\frac{(m-1)\mu}{2mp}+O(p^{-2})\right\}, \qquad
\beta_{2p+1}
=N_1(2p)^{1/m}\left\{1+\frac{m\mu+1}{2mp}+O(p^{-2})\right\}.
\end{align*}
Expressing these expansions in the original index $n$ yields
\begin{align}\label{eq:LTMcorr}
  \beta_n=N_1\,n^{1/m}\Bigl\{1+\frac{d(\Delta_n)}{n}
  +\mathcal{O}\bigl(n^{-2}\bigr)\Bigr\},
  \qquad
  d(\Delta_n)=\frac{\mu\bigl[(2m-1)\Delta_n-(m-1)\bigr]}{m},
\end{align}
where $N_1$ is the leading constant of \cite{LTM2026}.  Thus the coefficient
of $n^{-1}$ in $\ln\beta_n$ equals $-(m-1)\mu/m$ for even $n$ and $\mu$ for
odd $n$.  The two values differ by $(2m-1)\mu/m$, so that, exactly as in
Proposition~\ref{prop:impossible}, no expansion with parity-independent
coefficients is possible.  For $m=2$, \eqref{eq:LTMcorr} reduces to the case
$t=0$ of Theorem~\ref{thm:main}; see \eqref{eq:tzero}.  The statement
becomes correct if the coefficients are allowed to depend on the parity of
$n$, as in \eqref{eq:ansatz}.

The second is \cite[Example~1]{LTM2026}, the weight
$|x|^{2\lambda+1}\exp(-x^{10}-t_2x^4-t_1x^2)$.  There the coefficient of
$n^{-4/5}$ in $\beta_n$ is given as $\mu\Delta_n/(5\kappa)$, with
$\kappa=1260^{1/5}$.  By \eqref{eq:LTMcorr} with $m=5$ it should be
$\mu(9\Delta_n-4)/(5\kappa)$, that is, $-4\mu/(5\kappa)$ for even $n$ and
$\mu/\kappa$ for odd $n$.  The coefficient displayed in \cite{LTM2026} 
has the correct average over
the two parities but the wrong split between them.  It is exactly what one
obtains by expanding $\beta_{n\pm1}$ with the coefficients of $\beta_n$,
which is the step discussed above.  The later coefficients of that example
that involve $\Delta_n$ have to be recomputed in the same way.
}\end{rem}

\section{Ratio asymptotics for all real $t$}\label{sec:ratio}
    Theorem 4.4 of \cite{CJ2018} referred to
\cite[Theorem 2.1\blue{a}]{Damelin2004} when stating that, for $t,\lambda\in\R$,
\begin{align*}
  \frac{\beta_{n+1}}{\beta_n}=1+\mathcal{O}\bigl(n^{-1}\bigr),
  \qquad
  \frac{\beta_n}{a_n^2}=\frac14+\mathcal{O}\bigl(n^{-1}\bigr),
  \qquad n\to\infty,
\end{align*}
where $a_n$ is the Mhaskar--Rakhmanov--Saff number, defined by
\begin{align*}
  n=\frac{2}{\pi}\int_0^1\frac{a_n s\,Q'(a_n s)}{\sqrt{1-s^2}}\,\mathrm{d}s
\end{align*}
with $Q(x)=x^4-tx^2$. Theorem 2.1a of \cite{Damelin2004} concerns the
orthonormal polynomials with respect to the weight $w=|x|^{2\rho}\exp(-2Q_P)$ , where $Q_P$ is an even polynomial of fixed
degree and with nonnegative coefficients.

For the weight
\eqref{eq:weight} this means $W(x)=|x|^{\lambda+1/2}$ and
$Q_P(x)=\tfrac12\bigl(x^4-tx^2\bigr)$, not $x^4-tx^2$. 
Moreover,  Theorem 2.1a of \cite{Damelin2004}
assumes that $Q_P$ has nonnegative coefficients.  The coefficient of $x^2$
in $Q_P$ is $-t/2$, so that result covers only $t\le0$. For $t>0$ both statements follow instead from Theorem \ref{thm:main}. Hence, Theorem 4.4 of \cite{CJ2018} reads as follows:
\begin{teo} For $t{\in\mathbb{R}}$ and $\lambda>-1$, the recurrence coefficients $\beta_n(t;\lambda)$ satisfy
\begin{align}
  \frac{\beta_{n+1}(t;\lambda)}{\beta_n(t;\lambda)}
    &=1+\mathcal{O}\bigl(n^{-1}\bigr),
    \qquad n\to\infty, \label{eq:ratio}\\[4pt]
  \frac{\beta_n(t;\lambda)}{a_n^2(t)}
    &=\frac14+\mathcal{O}\bigl(n^{-1}\bigr),
    \qquad n\to\infty. \label{eq:MRSratio}
\end{align}
    Here $a_n$ is the Mhaskar--Rakhmanov--Saff number, defined by
\begin{align}\label{eq:MRS}
  n=\frac{2}{\pi}\int_0^1\frac{a_n s\,Q'(a_n s)}{\sqrt{1-s^2}}\,\mathrm{d}s,
\end{align}
with $Q(x)=\frac{1}{2} \left( x^4-tx^2 \right)$.
\end{teo}
\begin{proof}
Since $\int_0^1 s^2(1-s^2)^{-1/2}\,\mathrm{d}s=\pi/4$ and
$\int_0^1 s^4(1-s^2)^{-1/2}\,\mathrm{d}s=3\pi/16$, equation \eqref{eq:MRS}
with $Q(x)=\frac{1}{2}\left( x^4-tx^2 \right)$ gives $n=\tfrac34a_n^4-\frac{t}{2}a_n^2$, that is,
\begin{align*}
  a_n^2=\frac{t+\sqrt{t^2+12n}}{3}
  =4\Bigl(\sqrt{\frac{n}{12}}+\frac{t}{12}\Bigr)+\mathcal{O}\bigl(n^{-1/2}\bigr).
\end{align*}
{As} $\beta_n=\sqrt{\frac{n}{12}}+\frac{t}{12}+\mathcal{O}(n^{-1/2})$ for all $t\in\R$, {then} $\beta_n-\tfrac14a_n^2=\mathcal{O}(n^{-1/2})$ leads to \eqref{eq:MRSratio}. For  \eqref{eq:ratio},

\begin{align*}
  \frac{\beta_{n+1}}{\beta_n}
  =\Bigl(\frac{n+1}{n}\Bigr)^{1/2}\;
   \frac{1+b_1(n+1)^{-1/2}+\mathcal{O}(n^{-1})}
        {1+b_1n^{-1/2}+\mathcal{O}(n^{-1})}
  =1+\mathcal{O}\bigl(n^{-1}\bigr),
\end{align*}
since $b_1$ does not depend on $\Delta_n$ and
\begin{align*}
 (n+1)^{-1/2}-n^{-1/2}=n^{-1/2}\Bigl[\Bigl(1+\frac1n\Bigr)^{-1/2}-1\Bigr]=\mathcal{O}(n^{-3/2}).
\end{align*}
More precisely, by
\eqref{eq:b2split},
\begin{align*}
  \frac{\beta_{n+1}}{\beta_n}
  =1+\frac{1-3\mu(2\Delta_n-1)}{2n}+\mathcal{O}\bigl(n^{-3/2}\bigr).
\end{align*}
\end{proof}

\section{Concluding remarks}\label{sec:conclusion}

The error corrected in this note has a simple origin.  When the right-hand
side of the string equation alternates with the parity of $n$, the
coefficients of the expansion of $\beta_n$ alternate as well, and the
neighbours $\beta_{n\pm1}$ must be expanded with the coefficients of the
opposite parity.  Once this is taken into account, the coefficients follow
from an explicit recursion, and the theorem of Bauldry, M\'at\'e and Nevai
\cite{BMN1988} shows that the resulting series is a true asymptotic
expansion, not merely a formal one.  For $t=0$ we recover the expansion of
Lew and Quarles \cite{LewQuarles1983}. For general $t$, 
we give a direct derivation from the string equation, explicit coefficients 
through $b_6$, and a recursion for all subsequent coefficients.

The same mechanism is present whenever the weight contains the factor
$|x|^{2\lambda+1}$, in particular for the higher-order Freud weights
\eqref{eq:LTM}, 
whose recurrence
coefficients satisfy members of a discrete Painlev\'e~I hierarchy.  As
Remark~\ref{rem:LTM} shows for the results of \cite{LTM2026}, statements
about these weights should be checked with care whenever
$\lambda\neq-\tfrac12$.

\section*{Acknowledgements}
The research of K Jordaan was partially funded by the DSTI-NRF Centre of Excellence in Mathematical and Statistical Sciences (CoE-MaSS), South Africa. Opinions expressed and conclusions arrived at are those of the authors and not necessarily attributed to the CoE-MaSS.

\def\refjl#1#2#3#4#5#6#7{
\bibitem{#1}\textrm{\frenchspacing#2}, \textrm{#3},
\textit{\frenchspacing#4}, \textbf{#5}\ (#6)\ #7.}

\def\refjltoap#1#2#3#4#5#6#7{
\bibitem{#1} \textrm{\frenchspacing#2}, \textrm{#3},
\textit{\frenchspacing#4}, 
#6.}

\def\refpp#1#2#3#4{
\bibitem{#1} \textrm{\frenchspacing#2}, \textrm{#3}, #4.}

\def\refbk#1#2#3#4#5{\bibitem{#1} \textrm{\frenchspacing#2}, \textit{#3}, #4, #5.}

\def\refcf#1#2#3#4#5#6#7{
\bibitem{#1} \textrm{\frenchspacing#2}, \textrm{#3},
in: \textit{#4}, {\frenchspacing#5}, pp.\ #7, #6.}

\end{document}